\documentclass[11pt,reqno,a4paper]{amsart}
\usepackage[hmargin=27mm,vmargin=25mm,headheight=14pt,headsep=7mm]{geometry}
\usepackage[T1]{fontenc}
\usepackage{lmodern,microtype,amsmath,amssymb,amsthm,mathtools,booktabs}
\usepackage[colorlinks=true,linkcolor=blue,citecolor=blue,urlcolor=blue]{hyperref}
\hypersetup{pdftitle={A counterexample to classical freeness at a boundary admissible level}}
\newtheorem{theorem}{Theorem}[section]
\newtheorem{proposition}[theorem]{Proposition}
\newtheorem{lemma}[theorem]{Lemma}
\newtheorem{corollary}[theorem]{Corollary}
\theoremstyle{remark}
\newtheorem{remark}[theorem]{Remark}
\newcommand{\g}{\mathfrak g}
\newcommand{\C}{\mathbb C}
\newcommand{\gr}{\operatorname{gr}}
\newcommand{\Spec}{\operatorname{Spec}}
\newcommand{\Ad}{\operatorname{Ad}}

\newcommand{\tr}{\operatorname{tr}}
\newcommand{\DS}{\mathrm{DS}}
\newcommand{\ch}{\operatorname{ch}}
\newcommand{\cS}{\mathcal S}
\newcommand{\cO}{\mathcal O}
\newcommand{\rk}{\operatorname{rank}}
\newcommand{\frn}{\mathfrak n}
\numberwithin{equation}{section}
\title[A counterexample to classical freeness]{A counterexample to classical freeness\\ at a boundary admissible level}
\author{Tomoyuki Arakawa}
\address{Okinawa Institute of Science and Technology, Okinawa, Japan 904-0495}
\email{tomoyuki.arakawa@oist.jp}
\author{Xuanzhong Dai}
\address{School of Mathematics, Nanjing University, Nanjing 210093, China}
\email{xzdai@nju.edu.cn}
\date{}
\begin{document}
\begin{abstract}
We show that for every odd $n\ge3$ the boundary admissible affine
vertex algebra $L_{-3n/4}(\mathfrak{sl}_n)$ is not classically free.
On the associated scheme, the support of the kernel of the canonical
map from the arc algebra to the Li associated graded is precisely
the complement of the dense nilpotent orbit. For $n=3$ the kernel
survives localization at a root current. For the subregular
Drinfeld--Sokolov reduction we determine the first nonzero component
of the corresponding kernel by an exact rank computation. It has
conformal weight $45/2$ and dimension two, with one dimension in
each of charges $\pm1$.
\end{abstract}
\maketitle
\raggedbottom
\section{Introduction}
Let $A$ be a vertex algebra, $R_A=A/C_2(A)$ its $C_2$-algebra \cite{Zhu} and
$F^\bullet A$ its Li filtration
\cite{Li}. Denote by $J_\infty R_A$ the coordinate ring
of the arc scheme of $\Spec R_A$. Recall that $A$ is said to be
\emph{classically free} \cite{AEH,EH} if the canonical surjection
\begin{equation}\label{pi}
 \pi_A:J_\infty R_A\longrightarrow\gr^F A
\end{equation}
is an isomorphism. Set $K_A=\ker\pi_A$.

Kang, Lawrie and Song conjectured classical freeness for a family
including the simple affine vertex algebras of type $A$ at boundary
admissible levels \cite[after (1.11)]{KLS}. We give a counterexample
with $k+3=3/4$. Our proof uses their description of the $C_2$-algebra
\cite[(1.10)]{KLS}, proved in the simply laced case by Arakawa and
Yan \cite[Theorem~1]{AY}.
In Sections~2 and 3 we put
\[
 \g=\mathfrak{sl}_3,\qquad V=L_{-9/4}(\g),\qquad
 f=E_{12},\qquad W=H^0_{\DS,f}(V).
\]
We identify $\g$ with $\g^*$ by the trace form. Thus the symbol of the
current $e=E_{21}$ is the function $a(M)=M_{12}$. We write $a_0$ for
its zeroth jet. Charge refers to the action of the class of
$\operatorname{diag}(1,1,z)$ in $PGL_3$.

\begin{theorem}\label{main}
The localized map $(\pi_V)_{a_0}$ is not injective. In particular
$V$ is not classically free. Moreover, the first nonzero homogeneous
component of $K_W$ is
\[
 (K_W)_{45/2}=(K_W)_{45/2,1}\oplus(K_W)_{45/2,-1},\qquad
 \dim(K_W)_{45/2,\pm1}=1.
\]
\end{theorem}

The proof consists of two steps. First we use the localization theorem
of Arakawa, Dai and Song \cite[Theorem~3.12 and Lemma~3.13]{ADS}
to identify \eqref{pi} for $V[e^{-1}]$ with the localization of
$\pi_V$. Juillard's decomposition for the minimal Slodowy slice
\cite[Proposition~2.4.3 and Theorem~2.5.3]{Jui} separates the
orbit and slice coordinates on this open set. Arakawa's filtered
reduction theorem \cite{Ar} identifies the slice map with $\pi_W$.
Second we compute, in charge one,
\[
 \dim (J_\infty R_W)_{45/2,1}=17929,\qquad
 \dim W_{45/2,1}=17928 .
\]
The weight here is that of the reduction. We do not determine the
first weight of $K_V$ in the affine conformal grading.

By comparing the reductions associated with complementary
partitions, we obtain the following generalization.

\begin{theorem}\label{odd}
For every odd $n\ge3$, $V_n=L_{-3n/4}(\mathfrak{sl}_n)$ is not classically free.
\end{theorem}

Let $\cO_n$ be the dense nilpotent orbit in $Z_n=\Spec R_{V_n}$.
By Corollary~\ref{support},
\[
 \operatorname{Supp}_{R_{V_n}}K_{V_n}=|Z_n|\setminus\cO_n.
\]
Since $V_n$ is quasi-lisse, its singular support and the arc space of
its associated variety coincide as topological spaces
\cite[Theorem~9.2]{AM}. The failure of classical freeness is thus
scheme-theoretic.

The paper is organized as follows. In Section~2 we relate the
localization of $\pi_V$ at $a_0$ to $\pi_W$. In Section~3 we determine
the first nonzero homogeneous component of $K_W$ and complete the proof
of Theorem~\ref{main}. In Section~\ref{sec:comp} we compare the
$C_2$-algebras and characters of the reductions associated with
complementary partitions and prove Theorem~\ref{odd}. Finally, in
Section~5 we determine the support of $K_{V_n}$ on $Z_n$.

\bigskip
\noindent \textbf{Acknowledgements}.
Tomoyuki Arakawa is partially supported by JSPS KAKENHI Grant Numbers
25K21659 and 26H01997. 
Part of this paper was written during his stay at SLMath 
for the program
``Representation Theory Under the Influence of Quantum Field Theory".
%as the Mirzakhani Professor. 
He thanks the institute for its excellent working environment.

\bigskip
\noindent \textbf{Declaration of AI use.}
We used ChatGPT to assist in developing the arguments, checking the
computations in Section~3 and revising the manuscript.

\section{Localization at a root current}
Put $h=[e,f]=\operatorname{diag}(-1,1,0)$, $x=h/2$ and
$\cS=f+\g^e$. Set $Z=\Spec R_V$ and $Y=\Spec\gr^F V$.
Thus $Y\subset J_\infty Z\subset J_\infty\g$ are closed subschemes.
For an affine scheme $B$ we write $\C[B]$ for its coordinate ring.

\begin{proposition}\label{chart}
Set $P=\mathbb G_m\times\mathbb A^3$. There is a commutative diagram
of differential algebras
\[
\begin{array}{ccc}
 (J_\infty R_V)[a_0^{-1}] &\xrightarrow{\quad(\pi_V)_{a_0}\quad}&
          (\gr^F V)[a_0^{-1}]\\
 \big\downarrow\rlap{$\scriptstyle\,\sim$}&&
 \big\downarrow\rlap{$\scriptstyle\,\sim$}\\
 \C[J_\infty P]\otimes J_\infty R_W
 &\xrightarrow{\quad 1\otimes\pi_W\quad}&
 \C[J_\infty P]\otimes\gr^F W .
\end{array}
\]
The top map is the comparison for $V[e^{-1}]$.
Hence $(K_V)_{a_0}\cong\C[J_\infty P]\otimes K_W$.
\end{proposition}

\begin{proof}
The Hamiltonian $H=L_0-x_{(0)}$ gives the current of
$b\in\g_j=\{b:[x,b]=jb\}$ weight $1-j$. These weights are
nonnegative, and the current $e$ has weight zero. Thus we may apply
\cite[Theorem~3.12 and Lemma~3.13]{ADS} with $\C[e]$ acting in
degree zero. In $H$-degree $\Delta$ the increasing filtration of
\cite{ADS} satisfies $(F^{\rm inc}_{\Delta-p}V)_\Delta=(F^pV)_\Delta$,
since a monomial in the modes $(-1-n_i)$ has weight equal to the
sum of the weights of its factors plus $\sum_i n_i$. Thus
\[
 R_{V[e^{-1}]}\cong R_V[a^{-1}],\qquad
 \gr^F(V[e^{-1}])\cong(\gr^F V)[a_0^{-1}].
\]
Since a power series is invertible precisely when its constant
coefficient is invertible, the arc algebra of $R_V[a^{-1}]$ is
$(J_\infty R_V)[a_0^{-1}]$. This proves the assertion about the top arrow.

We use the action chart of \cite[Proposition~2.4.3]{Jui},
which gives the product in the geometric decomposition theorem
\cite[Theorem~2.5.3]{Jui}. To match the conventions, write
$e_{\mathrm J}=E_{12}$ and $f_{\mathrm J}=E_{21}$ for Juillard's
root vectors. His slice is $-f_{\mathrm J}+\g^{e_{\mathrm J}}$
under the trace identification. Conjugation by the matrix
\[
 q=\begin{pmatrix}0&-1&0\\1&0&0\\0&0&1\end{pmatrix}
\]
takes $(e_{\mathrm J},f_{\mathrm J})$ to $(-e,-f)$, hence takes
his slice to $\cS$ and his distinguished open set to $a\ne0$.
For $d=3$ the factors $K$ and $G_{\ge1}$ of the acting group
in that proposition become, after conjugation,
\[
 \left\{\operatorname{diag}(1,t,1)(1+wE_{31}):t\ne0\right\},
 \qquad
 \{1+uE_{21}+vE_{23}\},
\]
respectively. Their ordered product is $d(r)n$ with
$r=t^{-1}$, $d(r)=\operatorname{diag}(1,r^{-1},1)$ and
\[
 N=\left\{n(u,v,w)=
 \begin{pmatrix}1&0&0\\ u&1&v\\ w&0&1\end{pmatrix}\right\},
 \qquad
 S=\begin{pmatrix}
 T/2&1&0\\3U-3T^2/4&T/2&X\\ Y&0&-T
 \end{pmatrix}\in\cS .
\]
Thus, identifying $P$ with $\mathbb G_m\times N$ as a variety,
Juillard's chart is the isomorphism
\begin{equation}\label{open}
 P\times\cS\xrightarrow{\ \sim\ }\{M\in\g:M_{12}\ne0\},\qquad
 (r,n,S)\longmapsto\Ad(d(r)n)S .
\end{equation}
Here $a(\Ad(d(r)n)S)=r$, and $X,Y,T,U$ are polynomial coordinates
on $\cS$. Explicitly, set $r=M_{12}$ and $A=d(r)^{-1}Md(r)$.
Then $A_{12}=1$, and the condition $S=n^{-1}An\in\cS$ gives
\[
 v=-A_{13},\qquad w=A_{32},\qquad
 u=(A_{22}-A_{11}-A_{13}A_{32})/2.
\]
We pass to the schemes for the simple quotient using equivariance.

Both $J_\infty Z$ and $Y$ are stable under $J_\infty PGL_3$.
Indeed, their defining ideals are stable under $\g[t]$ by the
nonnegative current products on symbols. For each $m$ and $d$,
the polynomials of degree at most $d$ in the jets of order at most
$m$ form a finite-dimensional algebraic $J_m PGL_3$-module.
Its intersection with either ideal is stable under the Lie algebra
of $J_m PGL_3$, hence under this connected group. Every equation
belongs to such a subspace, so the arc group coaction preserves
the two ideals.

For an affine scheme $B\subset J_\infty\g$ write
$B_{\cS}=B\times_{J_\infty\g}J_\infty\cS$. Let $B$ be either
$J_\infty Z$ or $Y$. For any commutative $\C$-algebra $A$, an
$A$-point of $J_\infty\g$ with $a_0$ invertible has, by
\eqref{open} over $A[[t]]$, a unique expression
$M=\Ad(d(r)n)S$ with $(r,n)\in(J_\infty P)(A)$ and
$S\in(J_\infty\cS)(A)$. Group stability gives
$M\in B(A)$ if and only if $S\in B(A)$, using both $d(r)n$ and
its inverse. Thus the arc map of \eqref{open} identifies the
restriction of $B$ with $J_\infty P\times B_{\cS}$ as schemes.
These identifications carry the inclusion $Y\subset J_\infty Z$
to the product of the identity with the slice inclusion.

For the target observe that $\frn=\operatorname{Lie}N=\g_{1/2}\oplus\g_1$
and $\g_1=\C e$. Thus $f+\g_1^\perp$ is the hyperplane $a=1$,
corresponding to $r=1$ in \eqref{open}. Write $I_\infty$ for the ideal
generated by $a_0-1$ and $a_i$ for $i>0$. By
\cite[(61) and Theorem~4.5.9]{Ar},
\begin{align*}
 \gr^F W
 &\cong(\gr^F V/I_\infty\gr^F V)^{\frn[t]}\\
 &\cong\left(\C[J_\infty N]\otimes\C[Y_{\cS}]\right)^{\frn[t]}
 \cong\C[Y_{\cS}].
\end{align*}
Here $J_\infty N$ acts by left translations in the first factor. Every
function in $\C[J_\infty N]$ comes from a finite jet order, where
Lie algebra invariance implies group invariance by connectedness.
The latter invariants are constants by transitivity of translations.
The same argument applies with coefficients in $\C[Y_{\cS}]$,
by expressing a tensor in terms of linearly independent coefficients.

It remains to identify the map on the slice. The quotient and invariant
maps in (61) commute with translation and preserve Li degree, where
a jet of order $i$ has degree $i$. The degree-zero identification
is the finite reduction of \cite[Corollary~4.5.10 and
Theorem~4.6.1]{Ar}. Explicitly, it identifies $R_W$ with
$\C[Z\times_\g\cS]$ by evaluation at the identity of $N$ on
$(R_V/I R_V)^{\frn}$, where $I=(a-1)$.
Write $\theta:\gr^F W\xrightarrow{\sim}\C[Y_{\cS}]$ for the above
identification. The surjection from the universal $W$-algebra to
$W$ induces a surjection $q_{\rm red}:\C[J_\infty\cS]\to\gr^F W$
by \cite[Theorem~4.5.9(i)]{Ar}. Let $q_{\rm sl}$ be the restriction
from $\C[J_\infty\cS]$ to $\C[Y_{\cS}]$. By naturality of
\cite[(62)--(63)]{Ar} for the quotient from the universal affine
vertex algebra to $V$, we have $\theta\circ q_{\rm red}=q_{\rm sl}$.
Since both maps $q_{\rm red},q_{\rm sl}$ are differential algebra
homomorphisms and $q_{\rm red}$ is surjective, $\theta$ is an isomorphism of
differential algebras. For the universal algebra the maps
in degree zero are obtained from restriction to $a=1$ followed,
on invariants, by restriction to the slice. The induced map
$\C[\cS]\to R_W$ is therefore the quotient by the restriction
of the ideal of $Z$. This is the scheme identification also used in
\cite[(2)]{AY}.

As arcs preserve fiber products, $(J_\infty Z)_{\cS}=
J_\infty(Z\times_\g\cS)$. The slice inclusion accordingly induces a
differential algebra map $J_\infty R_W\to\gr^F W$ whose restriction
to $R_W$ is the inclusion of Li degree zero under the preceding
identification. The canonical map $\pi_W$ is the unique differential
algebra map extending this inclusion, by the universal property of
the arc algebra. This proves the commutativity of the diagram.
\end{proof}

\begin{remark}\label{stalk}
The kernel even survives localization at the point $f$ if $K_W\ne0$.
Indeed the point corresponds to $(1,1,f)$ under \eqref{open}. If
$s\in R_V$ satisfies $s(f)\ne0$ and kills $1\otimes b$ with
$0\ne b\in K_W$, evaluate the $P$-arc at the constant identity arc.
Then $(s|_{\cS})b=0$. This is impossible: all four slice coordinates
have positive weights, so the lowest weight component of this product
is $s(f)$ times the lowest weight component of $b$.
\end{remark}

\section{The subregular reduction}
\subsection{The four equations}
Write $\det(sI-M)=s^3+c_2(M)s+c_3(M)$. The invariant ring on
$\g$ is $\C[c_2,c_3]$. Hence the nonzero invariant potential of
degree five in \cite[Theorem~1]{AY} is proportional to $c_2c_3$.
On the matrix $S$ in Section~2 we have
\[
 \det(sI-S)=s^3-3Us-(XY+3TU-T^3).
\]
By \cite[Theorem~2]{AY}, $R_W$ is the Jacobi ring of the restriction
of the potential, which up to a nonzero scalar is
$U(XY+3TU-T^3)$. Differentiating with respect to $Y,X,T,U$ gives
\begin{equation}\label{four}
 R_W=\C[X,Y,T,U]/(XU,\ YU,\ U^2-T^2U,\ XY+6TU-T^3).
\end{equation}
In particular $U\ne0$ but $U^3=0$. Indeed there is no linear
term in any relation, and multiplying the last relation by $U$
gives $5TU^2=0$, whence $U^3=T^2U^2=0$. It is essential to keep $U$.

The grading of the reduction is given on the slice by
$S\mapsto t\Ad(t^x)S$, using the double cover if necessary
\cite[\S3.5]{Ar}. The torus acts on functions by inverse pullback
of conjugation. Thus the pairs (conformal weight, charge) are
\[
 X:(3/2,1),\quad Y:(3/2,-1),\quad T:(1,0),\quad U:(2,0).
\]

\subsection{The character}
Write $\ch W=\sum_{\Delta,c}\dim W_{\Delta,c}\,
 t^\Delta z^c$. The boundary character formula
\cite[Remark~1 and (9)--(11)]{KW} gives
\begin{equation}\label{kw}
 \ch W=
 \prod_{i\ge1}
 \frac{(1-t^{4i})^2(1-t^{4i-1})(1-t^{4i+1})
       \prod_{\epsilon,\delta=\pm1}(1-z^\epsilon t^{4i+\delta/2})}
 {(1-t^i)(1-t^{i+1})\prod_{\epsilon=\pm1}(1-z^\epsilon t^{i+1/2})}.
\end{equation}
Take the positive roots in the order $2,3,1$, so the roots of positive $x$-degree are positive. In the ratio to the universal affine vacuum character,
the boundary numerator has a factor at every $4i$ for every
weight space of the adjoint representation, counted with
multiplicity. Under reduction a weight with $h/2$-eigenvalue $b$
and charge $c$ gives $1-z^ct^{4i-b}$. The reduction factors
common to the two characters cancel, and the universal reduction
has one generator of each of the above four bidegrees.
Equivalently one may cancel the affine denominators before
specializing in \cite[(9)]{KW}. The vacuum term is normalized to
one and higher cohomology vanishes by \cite[Theorem~4.5.7]{Ar}.

Put $x=t^{1/2}$. Cancelling factors in \eqref{kw} gives
\begin{equation}\label{resclasses}
 \ch W=
 \prod_{\substack{m>0\\m\equiv 2,6\ (8)}}\frac1{1-x^m}
 \prod_{\substack{m>0\\m\equiv4\ (8)}}\frac1{(1-x^m)^2}
 \prod_{\substack{m>0\\m\equiv3,5\ (8)}}
             \frac1{(1-zx^m)(1-z^{-1}x^m)}.
\end{equation}
For clarity, start with $a_{0,0}=1$ and all other entries zero.
For each factor $(1-z^b x^m)^{-1}$ with $m\le45$ update
$a_{j,c}\gets a_{j,c}+a_{j-m,c-b}$ for $j=m,\ldots,45$
in increasing order. Include the repeated factors twice.
The bound $|c|\le15$ suffices. The last five entries of charge
one at odd exponents $37,39,41,43,45$ are
\[
            4574,\qquad6508,\qquad9185,\qquad12876,\qquad17928 .
\]
The Li filtration is finite in each conformal weight, so the
last entry is also the desired dimension of the associated graded.

\subsection{The arc algebra}
Write $A(s)=\sum_{i\ge0}A_i s^i$ for $A=X,Y,T,U$. Let $R_1,\ldots,R_4$
denote the relations in \eqref{four}, in the indicated order.
The arc ideal is generated by the coefficients of these four series
after substitution. We give the finite computation in detail.

Give each monomial three additive degrees $(b,c,d)$, where $b$ is
the sum of twice the weights of the undifferentiated letters, $c$
the charge and $d$ the sum of the jet indices. Thus
\[
 X_i:(3,1,i),\quad Y_i:(3,-1,i),\quad T_i:(2,0,i),\quad U_i:(4,0,i).
\]
Put $N=2\Delta=b+2d$ for twice the conformal weight. Write
$\mathcal M(b,c,d)$ for the monomials of these degrees. This set
is empty if $d<0$ or $b<3|c|$. The base weights and charges
$(b_\nu,c_\nu)$ of the relations are $(7,1),(7,-1),(8,0),(6,0)$.

For fixed $N,c$ and $0\le d\le (N-3|c|)/2$, take the elements of
$\mathcal M(N-2d,c,d)$ as columns. Put $b=N-2d$. The rows of
$D_{N,c,d}$ are the coefficient vectors of all
\begin{equation}\label{rows}
 m\,[s^j]R_\nu(X(s),Y(s),T(s),U(s)),\qquad
 m\in\mathcal M(b-b_\nu,c-c_\nu,d-j),
\end{equation}
where $1\le\nu\le4$ and $0\le j\le d$. For instance $[s^j]T(s)^2U(s)$
is the sum of $T_iT_kU_l$ over all ordered triples $i+k+l=j$,
including multiplicities. Since the generators are homogeneous for
all three degrees, \eqref{rows} spans the entire corresponding
component of the ideal. It follows that
\begin{equation}\label{sum}
 \dim(J_\infty R_W)_{N/2,c}
  =\sum_d\left(\#\mathcal M(N-2d,c,d)-\rk_{\mathbb Q}D_{N,c,d}\right).
\end{equation}

\begin{table}[ht]
\centering
\caption{The matrices $D_{45,1,d}$. Here $m$ is the number of columns,
$r$ the number of rows, $\rho$ the rank over $\mathbb Q$ and
$h=m-\rho$.}\label{table}
\small
\begin{tabular}{rrrrr@{\hspace{2.1em}}rrrrr}
\toprule
$d$&$m$&$r$&$\rho$&$h$&$d$&$m$&$r$&$\rho$&$h$\\
\cmidrule(r){1-5}\cmidrule(l){6-10}
0 & 48 & 140 & 47 & 1 & 11 & 21544 & 47582 & 20761 & 783 \\
1 & 154 & 551 & 152 & 2 & 12 & 20605 & 36100 & 19276 & 1329 \\
2 & 432 & 1630 & 427 & 5 & 13 & 17348 & 22923 & 14975 & 2373 \\
3 & 976 & 3855 & 966 & 10 & 14 & 12734 & 11740 & 9181 & 3553 \\
4 & 1991 & 7962 & 1971 & 20 & 15 & 7984 & 4796 & 4223 & 3761 \\
5 & 3621 & 14442 & 3585 & 36 & 16 & 4133 & 1422 & 1355 & 2778 \\
6 & 6090 & 23553 & 6025 & 65 & 17 & 1751 & 297 & 296 & 1455 \\
7 & 9332 & 34410 & 9222 & 110 & 18 & 564 & 38 & 38 & 526 \\
8 & 13211 & 45009 & 13026 & 185 & 19 & 130 & 1 & 1 & 129 \\
9 & 17109 & 52340 & 16809 & 300 & 20 & 21 & 0 & 0 & 21 \\
10 & 20199 & 53610 & 19713 & 486 & 21 & 1 & 0 & 0 & 1 \\
\bottomrule
\end{tabular}
\end{table}

To obtain Table~\ref{table}, enumerate the monomials recursively,
adjoining the letters in nondecreasing order. Group the nonzero
rows by their first nonzero column. In each group choose a pivot $p$
of smallest support. If $r$ is another row with the same leading
column $i$, replace it by
\[
 (p_i/g)r-(r_i/g)p,\qquad g=\gcd(p_i,r_i).
\]
Discard zero rows and divide out the content of each remaining row.
Keeping the pivot preserves the span over $\mathbb Q$; the leading
column of every new row is strictly later. Process columns in
increasing order. The number of pivots is therefore the rank.
A second computation uses arbitrary precision integers and a
different column order. Both give the same ranks in all $22$ blocks.
The numbers of columns and rows are $159978$ and $362401$ in total,
and the sum of the ranks is $142049$. Hence
\begin{equation}\label{gap}
 \dim (J_\infty R_W)_{45/2,1}=159978-142049=17929 .
\end{equation}
A rank modulo a prime alone would only give an upper bound on
the dimension in \eqref{gap}.

\begin{proof}[Proof of Theorem~\ref{main}]
Subtracting the coefficient of $x^{45}z$ in \eqref{resclasses}
from \eqref{gap} gives one. Interchanging $X,Y$ and replacing
$z$ by $z^{-1}$ gives the same conclusion in charge $-1$.

For the assertion about the first weight, it suffices by this symmetry to
use \eqref{sum} for
\[
 0\le N\le45,\qquad 0\le 3c\le N,\qquad c\equiv N\pmod 2 .
\]
These restrictions follow from the degrees of the four letters.
For the $192$ pairs in this range the same elimination and character
recurrence give
\[
 \sum_{\substack{N\le45\\c\ge0}}
 \left(\dim(J_\infty R_W)_{N/2,c}-[x^Nz^c]\ch W\right)x^Nz^c
 =x^{45}z .
\]
For example, on summing over \emph{all} charges, the last few dimensions are
\[
\begin{array}{c|rrrrr}
 N&41&42&43&44&45\\ \hline
 J_\infty R_W &32220&38599&46048&54948&65342\\
 \gr^F W &32220&38599&46048&54948&65340 .
\end{array}
\]
Since $\pi_W$ is surjective, this proves both assertions about $K_W$.
Now Proposition~\ref{chart} gives $(K_V)_{a_0}\ne0$, as required.
\end{proof}

\noindent\emph{Reproduction.}
With the accompanying files, compile \texttt{slice\_ranks.cpp} as
in the first lines of the file. The default run gives Table~\ref{table};
the option \texttt{-{}-range 0 45} gives all $192$ pairs.
Run \texttt{verify\_slice.py} for an independent check at $(45,1)$.

\section{Complementary partitions at denominator four}\label{sec:comp}
In this section we prove Theorem~\ref{odd}.
For odd $n\ge3$ let $V_n$ be as in the introduction and
denote by $W_\lambda$ its reduction at Jordan type
$\lambda\vdash n$ for the Dynkin grading.

Set $Z_n=\Spec R_{V_n}$ and $Y_n=\Spec\gr^F V_n$.
For a triple $(e,h,f)$ of type $\lambda$ let
$\mathfrak m=\bigoplus_{j\ge1}\g_j$ and
$\frn=\bigoplus_{j>0}\g_j$ for the $h/2$-grading of
$\g=\mathfrak{sl}_n$. Let $N$ be the unipotent group with Lie algebra
$\frn$. By \cite[Proposition~3.4.1]{Ar}, the action identifies
$J_\infty(f+\mathfrak m^\perp)$ with
$J_\infty N\times J_\infty\cS_f$, where $\cS_f=f+\g^e$.
Intersecting with $J_\infty Z_n$ and $Y_n$ gives the products
with their respective restrictions to $J_\infty\cS_f$,
by the same test-algebra argument as in Proposition~\ref{chart}.
Taking $\frn[t]$-invariants and using
\cite[Theorem~4.5.9(ii) and Corollary~4.5.10]{Ar} identifies the
restriction of the comparison map to $J_\infty\cS_f$ with
\[
 \pi_{W_\lambda}:\quad
 \C[J_\infty(Z_n\times_\g\cS_f)]=J_\infty R_{W_\lambda}
 \longrightarrow\gr^F W_\lambda.
\]
Indeed, the identification in degree zero is again evaluation at
the identity of $N$ in the finite reduction, and the map on arcs
is its differential extension as in Proposition~\ref{chart}.
In particular, classical freeness of $V_n$ would imply classical
freeness of each nonzero $W_\lambda$. It thus suffices to find a
reduction with nonzero kernel.

\begin{lemma}\label{positive-formal}
Let $E$ and $E'$ be finite-dimensional affine spaces with linear
$\mathbb G_m$-actions of strictly positive integral weights.
An equivariant formal isomorphism at their origins extends
uniquely to an equivariant polynomial isomorphism.
\end{lemma}
\begin{proof}
The pullback of a coordinate of weight $d$ is a formal power
series of weight $d$. In its monomial expansion, only monomials
of weighted degree $d$ can occur. Since every variable has
strictly positive weight, there are only finitely many such
monomials. The same applies to the equivariant formal inverse.
The polynomial maps are inverse because their composites agree
with the identities in the completions, and the polynomial
rings inject into their completions.
\end{proof}

\begin{lemma}\label{homogeneous-completion}
Let $A$ be a polynomial ring with strictly positive integral
weights on its variables, and let $\widehat A$ be its completion
at the ideal of the variables. For any homogeneous ideal
$I\subset A$ one has $I\widehat A\cap A=I$. In particular two
homogeneous ideals with the same extension to $\widehat A$ agree
in $A$.
\end{lemma}
\begin{proof}
Choose homogeneous generators $g_1,\ldots,g_l$ of $I$.
If $p\in I\widehat A\cap A$, write $p=\sum_i g_i h_i$ with
$h_i\in\widehat A$. The component of weight $d$ is
$\sum_i g_i(h_i)_{d-\deg g_i}$, where a negative component is
zero. Each component of $h_i$ is a polynomial by positivity.
Thus every component of $p$ lies in $I$, and their finite sum
lies in $I$.
\end{proof}

We use two consequences of the complement operation on partitions.
The corresponding vertex algebra duality was proposed in
\cite[(3.22)]{BMSSS}; we do not assume it.
\begin{lemma}\label{comp}
Let $0\le\lambda_i\le4$ for $1\le i\le r$, set $\mu_i=4-\lambda_i$,
and ignore zero parts. Assume that $n=|\lambda|$ and $n'=|\mu|$
are odd and at least three. Then
\[
 R_{W_\lambda}\cong R_{W_\mu}\quad\text{as graded commutative algebras},
 \qquad \ch W_\lambda=\ch W_\mu
\]
for unshifted ordinary characters.
\end{lemma}
\begin{proof}
Put $q=4$. By \cite[Theorems~1 and 2]{AY} and
\cite[Theorem~4.1(1), (3)]{Kang}, $Z_n$ is the critical
scheme of $[t^{q+1}]\det(1-tM)^{q/n}$ on $\mathfrak{sl}_n$ and
its support is $\{M:M^q=0\}$. In particular the reductions in the
statement are nonzero.

Choose the Jordan matrix $f$ with ones on the superdiagonals.
For the moment we omit zero blocks. We take the standard triple
with $h_i=\operatorname{diag}(1-\lambda_i,3-\lambda_i,\ldots,\lambda_i-1)$
on the $i$-th block.
Consider the transversal $f+D$ in $\mathfrak{sl}_n$ in which the
$(i,j)$ block of the perturbation has entries $a_{ij,b}$ in the
last row and columns $1\le b\le\min(\lambda_i,\lambda_j)$
and zero elsewhere. Thus $\sum_i a_{ii,\lambda_i}=0$.
For the action $X\mapsto t\operatorname{Ad}(t^{h/2})X$,
where $(e,h,f)$ is the triple, these coordinates have weights
$1+(\lambda_i+\lambda_j)/2-b>0$.

To justify using this transversal, note that $D$ pairs perfectly
under the trace with $\mathfrak g^f$: a rectangular intertwiner
of two Jordan blocks is determined by the first
$\min(\lambda_i,\lambda_j)$ entries of its last column.
The trace condition removes the scalar direction. Hence $D$ is
complementary to $[\mathfrak g,f]$. Let $L$ be an $h$-stable complement to $\mathfrak g^f$ in $\mathfrak g$.
The two maps
\[
 (u,v)\longmapsto \exp(\operatorname{ad}u)(f+v),
 \qquad u\in L,\quad v\in D\ \text{or}\ \mathfrak g^e,
\]
are formal isomorphisms at $(0,0)$ by their differentials.
Compose the first with the inverse of the second, restrict to
$u=0$ and project onto $\mathfrak g^e$. This gives a formal
isomorphism of the transversals since the differential is
projection along $[\mathfrak g,f]$. Write the resulting map as $v\mapsto v'(v)$. By construction there
is a formal $u(v)\in L$, vanishing at the origin, such that
\[
 f+v=\Ad(\exp u(v))(f+v'(v)).
\]
In particular the map preserves invariant polynomials. The two
formal coordinate maps are equivariant for the grading on the
transversals and for the action $u\mapsto\Ad(t^{h/2})u$ on $L$.
Indeed $t\Ad(t^{h/2})f=f$, and conjugation commutes with exponentiation.
We use the double cover to make the weights integral.
On $\g^e$ the weights are $1+j$ on $\g^e\cap\g_j$, with
$j\ge0$ by $\mathfrak{sl}_2$-theory. Lemma~\ref{positive-formal}
now gives a polynomial isomorphism between the two transversals.

Let $\Phi(X)=[s^{-1}]T(s)$ be the boundary potential, with
$T(s)=\det(sI-X)^{q/n}$ expanded with leading term $s^q$.
On $\cS_f$ the ideal of the restricted potential's critical scheme
is the restriction of the full gradient ideal by
\cite[Theorem~2 and Lemma~4]{AY}. The gradient, taken with respect
to the trace form on $\g$, is equivariant under conjugation.
Thus the displayed formal conjugation identifies the restrictions
of the full gradient ideals in the two completions: multiplication
by the conjugating matrices gives an invertible linear change of
the matrix entries over the completed ring. Both restricted ideals
are homogeneous, since $\Phi$ is homogeneous of weight $q+1$
for $X\mapsto t\Ad(t^{h/2})X$ and one may differentiate along a
homogeneous basis of $\g$. The polynomial isomorphism preserves
the grading, so Lemma~\ref{homogeneous-completion} identifies
these ideals in the polynomial rings as well.

Consequently $R_{W_\lambda}$ is computed on $f+D$ by the entries of
\begin{equation}\label{rescomp}
 [s^{-1}]\,T(s)(sI-X)^{-1}=0.
\end{equation}
Indeed, differentiating $\Phi(X)$ along $B$ gives
$-(q/n)[s^{-1}]\tr(T(s)(sI-X)^{-1}B)$, and the matrix in
\eqref{rescomp} is traceless since
$\tr(T(s)(sI-X)^{-1})=(n/q)T'(s)$ has zero $s^{-1}$ coefficient.
Thus its entries generate the full gradient ideal up to the
nonzero scalar $-q/n$.

We work over an arbitrary commutative $\C$-algebra, to keep the
scheme structure. Associate to $X\in f+D$ the monic block
presentation
\[
 P_{ij}(s)=\delta_{ij}s^{\lambda_i}
       -\sum_b a_{ij,b}s^{b-1}.
\]
For a zero block insert an identity entry with all other entries
in that row and column zero. Then $\det(sI-X)=\det P(s)$ and,
after omitting these identity entries, the submatrix of $(sI-X)^{-1}$
in the first rows and last columns of the blocks is $P(s)^{-1}$.
Indeed eliminating successive coordinates in $(sI-X)v=w$ uses
the first $\lambda_i-1$ equations in each block, leaving
$P(s)$ acting on the first coordinates. The eliminated pivots
are units and the two determinants are monic.

We claim that \eqref{rescomp} is equivalent to the polynomiality of
\begin{equation}\label{polycomp}
                         Q(s)=T(s)P(s)^{-1}.
\end{equation}
Write $B(s)=T(s)(sI-X)^{-1}$. If $[s^{-1}]B=0$ and
$[s^{-j}]B=0$ for some $j\ge1$, then
$[s^{-j-1}]B=([s^{-j}]T)I$ by $(sI-X)B=TI$.
Taking traces gives
$n[s^{-j}]T=-(nj/q)[s^{-j}]T$. Induction shows that $B$ is
polynomial. Also $T$ is polynomial by the same induction, so
$Q$ is polynomial, including its added diagonal entries.
Conversely $PQ=TI$ shows that $T$
is polynomial if $Q$ is. For each column of $B$ indexed by the
last vector of a block, its first coordinates are in $Q$, so
the whole column is polynomial by the successive equations
above. The last vectors of all blocks generate the defining
module under $X$: $X$ takes each nonfirst basis vector to its
predecessor plus a combination of last vectors. Since $X$
commutes with $B$, every column is polynomial. This proves the
claim.

Now $Q$ has the same form as $P$ for block sizes $\mu_i$.
In fact the entries of
$P^{-1}-\operatorname{diag}(s^{-\lambda_i})$ have degree at
most $-\max(\lambda_i,\lambda_j)-1$ in $s$.
To see this expand the inverse around its diagonal leading term:
each path from $i$ to $j$ with $l$ perturbation factors has
degree at most $-\lambda_i-l$ by bounding each factor by
the degree of its column minus one, and at most
$-\lambda_j-l$ by using its row instead.
Since $T=s^q+O(s^{q-2})$, this estimate gives
\[
 Q_{ij}(s)=\delta_{ij}s^{\mu_i}
       +O\bigl(s^{\min(\mu_i,\mu_j)-1}\bigr),
 \qquad \mu_i=q-\lambda_i.
\]
Here $O(s^d)$ refers to a formal Laurent series with no terms
of degree greater than $d$; the estimate is valid over an arbitrary
commutative coefficient ring. Since $Q$ is polynomial, it follows that
\[
 Q_{ij}(s)=\delta_{ij}s^{\mu_i}
       -\sum_{b=1}^{\min(\mu_i,\mu_j)}a'_{ij,b}s^{b-1}.
\]
In particular, if $\lambda_i=q$, then $\mu_i=0$ and the $i$-th
row and column of $Q$ consist of an identity entry and zeros.
Such identity blocks are omitted in the complementary presentation.
If $\lambda_i=0$, then $Q_{ii}=T$ and $a'_{ii,q}=0$ since
$[s^{q-1}]T=0$. For $0<\lambda_i<q$, the coefficient of
$s^{\mu_i-1}$ in $Q_{ii}$ is $a_{ii,\lambda_i}$ for the same
reason. If $\lambda_i=q$, polynomiality gives
$a_{ii,q}=[s^{-1}]Q_{ii}=0$. Hence
\[
 \sum_{\mu_i>0}a'_{ii,\mu_i}
       =-\sum_{\lambda_i>0}a_{ii,\lambda_i}=0,
\]
so the complementary presentation satisfies the trace-zero condition.

We spell out why the construction is an involution over every
commutative $\C$-algebra $A$, including nonreduced ones. All
fractional powers below are normalized at $s=\infty$: for
$F(s)=s^d(1+u(s))$, with $u(s)\in s^{-1}A[[s^{-1}]]$, define
\[
 F(s)^\alpha=s^{d\alpha}\sum_{k\ge0}
              \binom{\alpha}{k}u(s)^k
\]
whenever $d\alpha$ is integral. Each coefficient is a finite
sum, and the usual identities for rational powers hold over $A$
because $A$ is a $\C$-algebra. In particular, these normalized
powers are unique. The identities
\[
 T=(\det P)^{q/n},\qquad Q=TP^{-1},\qquad n'=qr-n
\]
therefore give, in the formal Laurent series ring,
\[
 \det Q=\frac{T^r}{\det P}
       =(\det P)^{n'/n},\qquad
 (\det Q)^{q/n'}=T.
\]
Thus the normalized potential associated with $Q$ is exactly
$T_Q=(\det Q)^{q/n'}=T$. Since $Q^{-1}=T^{-1}P$, applying
the construction a second time gives
\[
 T_Q Q^{-1}=P.
\]
This also proves that $Q$ satisfies the complementary polynomiality
condition. The coefficients of the polynomial part of $TP^{-1}$
are polynomial expressions in the coefficients of $P$: at each
specified power of $s$, only finitely many terms of the formal
inverse and of the normalized power contribute. Consequently the
construction and its inverse are morphisms of schemes, not merely
bijections on closed points. The two composites are the identity
on $A$-points for every commutative $\C$-algebra $A$, hence are
identity morphisms. This establishes the scheme-theoretic
involution.

For the grading put
$D_\lambda(t)=\operatorname{diag}(t^{\lambda_i/2})$.
Then $P(s)$ transforms as $D_\lambda(t)P(s/t)D_\lambda(t)$,
and $T(s)$ as $t^qT(s/t)$. Hence $Q$ transforms by the same
rule with $D_\mu$. This proves the graded algebra assertion.

For the ordinary character, a spin $j$ summand of the adjoint
representation under the triple contributes the factor
\[
 C_j=\frac{\prod_{i\ge1}\prod_{a=-j}^j(1-t^{qi-a})}
                 {\prod_{l\ge0}(1-t^{1+j+l})}
\]
by \cite[(9)--(11)]{KW} and \cite[Theorem~4.5.7]{Ar}, just as
in Section~3. Here $a$ increases by one. The lowest vector
supplies the universal generator and the weight spaces give
the boundary numerator. We have $C_jC_{q-1-j}=1$. Indeed the
generating function of the numerator exponents with multiplicity is
\[
 \frac{t^{q-j}-t^{q+j+1}}{(1-t)(1-t^q)}.
\]
Adding the same expression for $q-1-j$ gives
$(t^{1+j}+t^{q-j})/(1-t)$, the generating function for the
denominator exponents. In particular $C_{(q-1)/2}=1$.

By Clebsch--Gordan, the ordered pair of blocks $i,k$ contributes
the spins from $|\lambda_i-\lambda_k|/2$ to
$(\lambda_i+\lambda_k)/2-1$ in steps of one. This interval is
empty for a zero block. Under complementation the lower endpoint
stays fixed and the upper endpoint becomes
$q-(\lambda_i+\lambda_k)/2-1$. The excess interval on either side
is stable under $j\mapsto q-1-j$, so its factors cancel. The
scalar summand removed in passing to trace zero is the same on
both sides. This proves the character equality.
\end{proof}

\begin{proof}[Proof of Theorem~\ref{odd}]
By Lemma~\ref{comp}, complementary partitions give the same
graded dimensions of the kernel: take arcs of the isomorphism of
$C_2$-algebras and subtract the ordinary characters. Now $(2,1)$
has complement $(2,3)$. For $a\ge0$ the two remaining applications
of the lemma are
\[
\begin{array}{c|c|c}
 n&\lambda&\mu\\\hline
 4a+3&(4^a,2,1)&(0^a,2,3)\\
 4a+5&(4^a,3,2)&(0^a,1,2).
\end{array}
\]
Consequently the reduction in each row has kernel of dimension
two in weight $45/2$ by Theorem~\ref{main}. The implication at
the beginning of this section finishes the proof.
\end{proof}

\section{The support of the kernel}

\begin{lemma}\label{smooth-arcs}
Let $p:X\to B$ be a smooth morphism of finite type $\C$-schemes,
with image $U\subset B$. Write $\operatorname{ev}_0:J_\infty B\to B$
for evaluation at zero. Then $U$ is open and
\[
 J_\infty X\longrightarrow \operatorname{ev}_0^{-1}(U)
\]
is faithfully flat. In particular, a closed immersion over
$\operatorname{ev}_0^{-1}(U)$ is an isomorphism if its base change
along this map is an isomorphism.
\end{lemma}
\begin{proof}
The image is open because $p$ is smooth. Locally on the source and
target a smooth morphism factors through an \'etale map to
relative affine space. If $X'\to B'$ is \'etale, formal \'etaleness
gives
\[
 J_\infty X'\cong X'\times_{B'}J_\infty B'.
\]
Indeed, for each test algebra a lift at order zero determines
compatible unique lifts at all finite jet orders. Also
$J_\infty(\mathbb A^d_{B'})\cong J_\infty B'\times
J_\infty\mathbb A^d$, whose projection is flat because it adds
polynomial variables. Arcs in an open subscheme form the open
subscheme given by evaluation at zero. Hence the local
factorizations prove flatness.

For surjectivity, let an arc over a field $K$ have base point in
$U$. After a field extension $L/K$ choose a point of $X$ over its
base point and a smooth chart at that point. Lift the extended
arc to the relative affine space in the chart by taking its
additional coordinates to be constant, equal to those of the
chosen point. The \'etale lifting property then gives an arc of
$X$ over $L$ above the given arc. This proves surjectivity on
scheme points. Finally the ideal sheaf of a closed immersion
pulls back to its extended ideal under a flat map. If the pullback
immersion is an isomorphism, this extended ideal is zero, hence
the original ideal is zero by faithful flatness.
\end{proof}

\begin{corollary}\label{support}
On the base $\Spec R_{V_n}$ the support of $K_{V_n}$ is the
complement of the dense nilpotent orbit.
\end{corollary}
\begin{proof}
By the slice argument at the beginning of Section~\ref{sec:comp}, the
restriction of the comparison to $J_\infty\cS_f$ is $\pi_{W_\lambda}$.
Its kernel is the image of $K_{V_n}$ in the restricted source
algebra, since the comparison is surjective and restriction
takes both algebras modulo the slice equations. If
$0\ne b\in K_{W_\lambda}$ is the restriction of $k\in K_{V_n}$
and $sk=0$ for some $s\in R_{V_n}$ with $s(f)\ne0$, then
$(s|_{\cS_f})b=0$. The slice grading is positive, so the lowest
weight term of this product is $s(f)$ times the lowest weight
term of $b$, as in Remark~\ref{stalk}. Thus $K_{V_n}$ survives
at each of the two types $\lambda$ in the proof of Theorem~\ref{odd}, for its
respective value of $n$. It then survives on the orbit closure:
the $G$-span of $k$ is finite dimensional for $G=SL_n$, and
the $R_{V_n}$-submodule it generates has closed $G$-stable support.
The dense types are $(4^a,3)$ and $(4^{a+1},1)$, respectively.
Every smaller type is dominated by the corresponding $\lambda$:
the sum of the first $a+1$ parts is at most $4a+2$ and $4a+3$,
respectively. By the dominance order this accounts for the
entire boundary.

For the dense types the slice ring is $\C$. Indeed, for $(3)$
the principal slice has coordinates $c_2,c_3$ and potential $c_2c_3$
up to a nonzero scalar. By Lemma~\ref{comp}, $(3,0^{a+1})$ gives
$(4^{a+1},1)$, in particular $(4,1)$ for $a=0$. Applying the lemma
to $(4,1,0^a)$ now gives $(4^a,3)$. Thus the slice comparison
is an isomorphism, since its source is $J_\infty\C=\C$ and the
reduction is nonzero.

Let $f$ now be of the dense type and let $p:G\times\cS_f\to\g$
be the action map. Its differential at $(1,s)$ has image
$[\g,s]+\g^e=\g$ by transversality of the Slodowy slice
(see \cite[Lemma~4]{AY}), and translation in $G$ gives
surjectivity at every point. Since source and target are smooth
over $\C$, $p$ is smooth. Its open image $U$ contains the orbit
of $f$. Pulling back
$Y_n\hookrightarrow J_\infty Z_n$ along $J_\infty p$ gives
\[
 J_\infty G\times (Y_n\times_{J_\infty\g}J_\infty\cS_f)
 \ \hookrightarrow\ 
 J_\infty G\times J_\infty(Z_n\times_\g\cS_f).
\]
Indeed, for every test algebra conjugation by a group arc and
its inverse preserve the two defining ideals, as in
Proposition~\ref{chart}. This product immersion is an isomorphism
by the slice comparison. Lemma~\ref{smooth-arcs}, applied after
base change to $J_\infty Z_n\cap\operatorname{ev}_0^{-1}(U)$,
therefore gives an isomorphism over this open subscheme.
In particular $K_{V_n}$ vanishes after restriction to arcs
based in the dense orbit.
\end{proof}

\end{document}